\documentclass[11pt,letterpaper]{article}
\usepackage[letterpaper,margin=1in]{geometry}
\usepackage[shrink=35,stretch=35]{microtype}
\usepackage{titlesec}
\titlespacing*{\section}{0pt}{2ex plus .6ex minus .4ex}{1ex plus .2ex minus .2ex}
\usepackage[T1]{fontenc}
\usepackage{lmodern}
\usepackage{amsmath,amssymb,amsthm,mathtools}
\usepackage{enumitem}
\usepackage{wrapfig}
\usepackage{tikz}
\usetikzlibrary{arrows.meta}
\usepackage{hyperref}
\usepackage[capitalise,noabbrev,nameinlink]{cleveref}

\numberwithin{equation}{section}
\newtheorem{theorem}{Theorem}[section]
\newtheorem{lemma}[theorem]{Lemma}
\newtheorem{corollary}[theorem]{Corollary}
\theoremstyle{remark}
\newtheorem{remark}[theorem]{Remark}
\AddToHook{env/lemma/begin}{\crefalias{theorem}{lemma}}
\AddToHook{env/corollary/begin}{\crefalias{theorem}{corollary}}
\AddToHook{env/remark/begin}{\crefalias{theorem}{remark}}

\colorlet{figL}{blue!65!black}
\colorlet{figR}{orange!90!black}
\colorlet{figF}{red!80!black}

\setlist{itemsep=1pt,topsep=2pt,parsep=0pt}
\AtBeginDocument{
  \setlength{\abovedisplayskip}{7pt plus 2pt minus 3pt}
  \setlength{\belowdisplayskip}{7pt plus 2pt minus 3pt}
  \setlength{\topsep}{5pt plus 2pt minus 2pt}
}

\title{\vspace{-3em}Symmetric Groups as Cubic Expanders}

\author{Assaf Reiner\thanks{Department of Mathematics, The Hebrew University of Jerusalem, Israel. Email: \texttt{assaf.reiner@mail.huji.ac.il}. Supported by the European Research Council (ERC) under the European Union's Horizon 2020 (N. 882751), and in part by a grant of access to OpenAI models through the ChatGPT for Academic Researchers program.}}

\date{\vspace{-2.95em}}

\hypersetup{pdfauthor={Assaf Reiner}, pdftitle={Symmetric Groups as Cubic Expanders},
  colorlinks=true, linkcolor=blue!60!black, citecolor=green!40!black,
  urlcolor=blue!60!black}

\begin{document}
\maketitle

\begin{abstract}
Kassabov proved that the alternating and symmetric groups are expanders with a bounded number of generators. Starting from his generators, we reduce this number to two, one of them an involution. Thus all these groups have non-bipartite cubic Cayley graphs with a uniform two-sided spectral gap. For $S_n$ we also obtain bipartite ones. Both the number of generators and the degree are the smallest possible. This resolves an open problem discussed by Breuillard, Green, Guralnick and Tao, by Breuillard and Lubotzky, and by Parzanchevski and Puder.
\end{abstract}

\section{Introduction}
\label{sec:introduction}
Expander graphs are sparse graphs that are nevertheless highly connected. Formally, let $\Gamma$ be a connected $k$-regular graph, so $k$ is a simple eigenvalue of its adjacency matrix. We say that $\Gamma$ is a \emph{one-sided $\varepsilon$-expander} if every other eigenvalue $\lambda$ satisfies $\lambda\le k-\varepsilon$, and a \emph{two-sided $\varepsilon$-expander} if $|\lambda|\le k-\varepsilon$. We are interested in infinite families of graphs with $k$ bounded and $\varepsilon>0$ fixed. See \cite{HLW06} for an extended exposition and various applications of expanders.

Every nonabelian finite simple group is generated by two elements. Can the two generators be chosen so that the resulting Cayley graphs are expanders? A bounded number of generators suffices \cite{Kas07,KLN06,Lub11,BGT11}, and for groups of Lie type of bounded rank even a random pair of elements works with high probability \cite{BGGT15}. For the alternating groups, Kassabov constructed expanding generating sets of bounded size.

\begin{theorem}[Kassabov \cite{Kas07}]
\label{thm:kassabov}
There are constants $r$ and $\varepsilon>0$ such that every $A_n$ has an explicit symmetric generating set $\Sigma_n$ with $|\Sigma_n|\le r$, for which $\mathrm{Cay}(A_n,\Sigma_n)$ is a one-sided $\varepsilon$-expander.
\end{theorem}

Expanding \emph{pairs} of generators for $A_n$ were known only for sparse families of degrees, such as $n=p^7-1$ for odd primes $p$ \cite[Theorem~1.5(ii)]{CK23}. Following Kassabov's theorem, it is natural to ask whether such pairs exist for every $n$. This question appears in \cite[p.~1370]{BGGT15}, \cite[Problem~3.1(b)]{BL22} and \cite[Section~4]{PP20}. We answer it positively, for the symmetric groups as well, and with one of the generators an involution. The resulting graphs are cubic, which is the least possible degree, since a connected graph of degree two is a cycle.

\begin{theorem}
\label{thm:main}
There is $\varepsilon>0$ such that for every $n\ge5$, each of the groups $A_n$ and $S_n$ has explicit generators $a,b$ with $b^2=1$, whose cubic Cayley graph is a two-sided $\varepsilon$-expander.
\end{theorem}

The Cayley graphs of \cref{thm:main} are non-bipartite, as implied by two-sided expansion. In fact, connected Cayley graphs of $A_n$ are never bipartite, since $A_n$ has no subgroup of index two. The group $S_n$, however, also admits bipartite Cayley graphs, and this occurs if and only if both generators are odd. The spectrum of a bipartite graph is symmetric about zero, so one-sided expansion is the best we can hope for. In the case of $S_n$, our construction gives $a$ even and $b$ odd. Thus, replacing $a$ by $a'=ab$ gives two odd generators $a',b$ of $S_n$, since $a=a'b$. The new graph still expands, since replacing generators by bounded words in new generators changes the one-sided spectral gap only by a constant factor (see \cref{lem:principle}). We obtain:

\begin{corollary}
\label{cor:bipartite}
There is $\varepsilon'>0$ such that for every $n\ge5$, $S_n$ has explicit odd generators $a',b$ with $b^2=1$, whose bipartite cubic Cayley graph is a one-sided $\varepsilon'$-expander.
\end{corollary}

\paragraph{Proof strategy.}
\looseness=-1 The proof relies on a general principle. Let $G$ be a finite group which is boundedly generated by subgroups $H_k$, each an expander with respect to a generating set $\Sigma^{(k)}$ of bounded size. If every element of the $\Sigma^{(k)}$'s can be written as a word of bounded length in $T\subseteq G$, then $\operatorname{Cay}(G,T)$ is an expander. Here all the bounds are uniform. The precise statement is \cref{lem:principle}, which we prove in \cref{sec:kazhdan}. Thus the proof has two steps: (1) find such subgroups; (2) design a pair of generators in which the elements of the $\Sigma^{(k)}$'s are short words. For simplicity, assume that $G=A_n$; the case of $S_n$ requires only a small modification.

\looseness=-1 Identify the letters that $A_n$ permutes with $\mathbb{Z}/n\mathbb{Z}$, which we view as a circle, and let $I=\{0,\dots,m-1\}\subseteq \mathbb{Z}/n\mathbb{Z}$ be an interval in it, for some multiple $m$ of 4 which is at least a constant fraction of $n$. We define the rotation $a\in A_n$ by $a(x)=x+m/2 \pmod{n}$. In order to apply the principle above, we consider the subgroups $H_k \coloneqq a^k\operatorname{Alt}(I)a^{-k}=\operatorname{Alt}(a^kI)$, for $0\leq k\leq K$ with $K$ constant. The $H_k$'s indeed boundedly generate $A_n$, as we prove in \cref{sec:spread}. Moreover, conjugation by $a^k$ maps Kassabov's expanding generating set $\Sigma\coloneqq \Sigma_m$ of $\operatorname{Alt}(I)\cong A_m$ to $\Sigma^{(k)}\coloneqq a^k\Sigma a^{-k}\subseteq H_k$, so they all form expanders by \cref{thm:kassabov}. This concludes step 1.

\looseness=-1 For step 2, we design a pair of generators $a,b$ with $b$ an involution, for which every element of $\Sigma^{(k)}$ can be written as a short word in these generators. Since $k$ is bounded, it suffices to do so for $\Sigma$. We take the rotation $a$ from step 1, and it remains to construct the involution $b$ carefully. This is the subtle part of the proof. We use a trick of Hall \cite[Section~1.5 and Theorem~7]{Hal61}, which allows us to store several permutations in a single global one. We carry this out by proving that every $\sigma\in A_m$ (and in particular every $\sigma\in \Sigma$) can be written as $\sigma=[u,v][u',v']$, where $u,v,u',v'$ are involutions in $S_m$. Thus the elements of $\Sigma$ can be written using at most $4r$ involutions $u_j$ on $I$, for $r$ from \cref{thm:kassabov}. We define $b$ by spreading the action of these involutions over the circle, on disjoint rotations of $I$. For each $j$, a suitable rotation $b_j$ of $b$ by a power of $a$ acts on $I$ as $u_j$, and for $i\neq j$ the supports of $b_i$ and $b_j$ intersect only on $I$. Hence $[b_i,b_j]=[u_i,u_j]$, and we recover all these commutators, and thus $\Sigma$, as words of bounded length in $a$ and $b$. This concludes step 2, and is established in \cref{sec:pair}.

Both steps are gathered into a full proof in \cref{sec:proof}, where we use the fact that these words have even length in order to make the expansion two-sided.

\section{Expansion and Kazhdan constants}
\label{sec:kazhdan}
Let $H$ be a finite group. It acts unitarily on the regular representation $\ell^2(H)$, endowed with the standard inner product, by $(hf)(x)=f(xh)$. Let $S$ be a finite multiset of elements of $H$ which is symmetric, i.e. closed under inverses. The group-algebra element $A_S=\sum_{s\in S}s$ with its action on $\ell^2(H)$ is the adjacency operator of $\operatorname{Cay}(H,S)$. Since $S$ is symmetric, $A_S$ is self-adjoint, and therefore has real spectrum. Moreover, $|S|$ is always an eigenvalue corresponding to the constant eigenfunction $\mathbf{1}$. Thus $\operatorname{Cay}(H,S)$ is a one-sided $\varepsilon$-expander if every eigenvalue $\lambda$ of $A_S$ on $\mathbf{1}^\perp$ satisfies $\lambda\leq |S|-\varepsilon$, and we then say that $A_S$ has \emph{one-sided spectral gap} $\varepsilon$.

For $v$ in a unitary representation of $H$, let $d_v(g)=\left\Vert gv-v\right\Vert$ be the \emph{displacement} of $g\in H$, and for $X\subset H$ let $D_v(X)=\max_{x\in X}d_v(x)$. By unitarity $d_v(g)=d_v(g^{-1})$, and by the triangle inequality,
\begin{equation}
    \label{triangle-inequality}
    d_v(gh)\leq d_v(g)+d_v(h)
\end{equation}
We will also use the following identity:
\begin{equation}
\label{expand-the-squares}
    \sum_{s\in S}d_{v}\left(s\right)^{2}=\sum_{s\in S}\left\langle sv-v,sv-v\right\rangle =2\left|S\right|\left\Vert v\right\Vert ^{2}-2\left\langle A_{S}v,v\right\rangle
\end{equation}
For a unitary representation $V$ without nonzero invariant vectors, the projection $P:V\to V^H$, $P(v)=\frac{1}{\left|H\right|}\sum_{h\in H}hv$, is identically zero. Thus,
\begin{equation}
\label{no-invariant-vectors}
    v=\frac{1}{\left|H\right|}\sum_{h\in H}\left(v-hv\right)\quad\Rightarrow\quad\left\Vert v\right\Vert \leq D_{v}\left(H\right)
\end{equation}

The following standard lemma (see \cite[Proposition~1]{KLN06}) shows that a spectral gap of $A_S$ is equivalent to the displacements of $H$ being controlled by those of $S$; namely, if $h$ moves $v$ by a definite amount, there must exist an element of $S$ that also moves $v$ by a definite amount. We add a full proof for completeness.
\begin{lemma}
\label{lem:kazhdan}
    Let $H$ be a finite group, and let $S\subset H$ be a finite symmetric multiset. The following are equivalent:
    \begin{enumerate}
        \item $A_S$ has one-sided spectral gap $\varepsilon$ for some $\varepsilon>0$.
        \item There is $C>0$ such that $D_v(H)\leq C D_v(S)$ for every $v$ in any unitary representation of~$H$.
    \end{enumerate}
    Moreover, $C$ can be chosen to depend only on $\varepsilon$ and $|S|$, and $\varepsilon$ to depend only on $C$.
\end{lemma}
\begin{proof}
    $1\Rightarrow2$: Let $v$ be a vector in some unitary representation $V$ of $H$. Without loss of generality we may assume that $V$ is finite-dimensional, otherwise we can restrict to $\operatorname{Span}\{hv:h\in H\}$. Let $v=v_0+w$ be the decomposition of $v$ where $v_0\in V^H$ and $w\in (V^H)^\perp$. In particular, $d_w=d_v$.
    Decompose $V=V^H\oplus(V^H)^\perp$ into irreducible representations. Each irreducible component of $(V^H)^\perp$ is nontrivial, so it occurs in $\mathbf{1}^\perp\subset\ell^2(H)$. Thus by assumption the eigenvalues of $A_S$ on $(V^H)^\perp$ are at most $|S|-\varepsilon$. By
    \cref{expand-the-squares},
    \begin{gather*}
    2\varepsilon\left\Vert w\right\Vert ^{2}\leq\sum_{s\in S}d_{w}\left(s\right)^{2}\leq\left|S\right|D_{w}\left(S\right)^{2}
    \shortintertext{and}
    D_{v}\left(H\right)\leq D_{w}\left(H\right)\leq2\left\Vert w\right\Vert \leq\sqrt{\frac{2\left|S\right|}{\varepsilon}}D_{w}\left(S\right)=\sqrt{\frac{2\left|S\right|}{\varepsilon}}D_{v}\left(S\right)
    \end{gather*}
    so we can take $C=\sqrt{2|S|/\varepsilon}$.

    $2\Rightarrow1$: Let $v$ be a unit eigenvector of $A_S$ on $\mathbf{1}^\perp$ with eigenvalue $\lambda$. This representation has no nonzero invariant vectors: if $f\in\mathbf{1}^\perp$ is invariant, then $f(x)=(x^{-1}f)(x)=f(e)$, so $f$ is constant, and hence zero. Thus by \cref{no-invariant-vectors} and by assumption:
    $$
    1\leq D_{v}\left(H\right)^{2}\leq C^{2}D_{v}\left(S\right)^{2}\leq C^{2}\sum_{s\in S}d_{v}\left(s\right)^{2}\leq2C^{2}\left|S\right|-2C^{2}\lambda
    $$
    and rearranging gives $\lambda\leq|S|-1/(2C^2)$, so we can take $\varepsilon=1/(2C^2)$.
\end{proof}

\begin{remark}
    The \emph{Kazhdan constant} is defined by $\kappa(H,S)=\inf_vD_v(S)$ where $v$ runs over all unit vectors in unitary representations of $H$ without nonzero invariant vectors. One can easily show that for a family of pairs $(H_i,S_i)$ with $|S_i|$ bounded, the two conditions above hold uniformly if and only if $\kappa(H_i,S_i)$ is uniformly bounded below by some positive constant $\kappa$. Thus, the lemma is just the standard fact that expansion is equivalent to a uniform bound on the Kazhdan constant.
\end{remark}

\cref{lem:kazhdan} is the main tool in proving the following lemma, which is a formal version of the principle described in the introduction. It is a variant of \cite[Lemma~1]{KLN06}.

\begin{lemma}
\label{lem:principle}
    Let $G$ be a finite group, let $T$ be a symmetric multiset of elements of $G$, and let $H_k\leq G$ be subgroups with symmetric subsets $\Sigma^{(k)}\subseteq H_k$ of size at most $r$, such that each $\operatorname{Cay}(H_k,\Sigma^{(k)})$ is a one-sided $\varepsilon$-expander. Assume that for some $\ell\in\mathbb{N}$,
    \begin{enumerate}
        \item every element of $G$ is a product of at most $\ell$ elements of the $H_k$'s and of $T$;
        \item every element of the $\Sigma^{(k)}$'s is a word of length at most $\ell$ in $T$.
    \end{enumerate}
    Then $\operatorname{Cay}(G,T)$ is a one-sided $\varepsilon'$-expander, where $\varepsilon'>0$ depends only on $\varepsilon$, $\ell$ and $r$.
\end{lemma}
\begin{proof}
    Let $v$ be a vector in some unitary representation of $G$. By the first condition and the triangle inequality \eqref{triangle-inequality}, $D_{v}(G)\leq\ell\max_k D_{v}(H_{k})+\ell D_{v}(T)$. By the expansion assumption and the first direction of \cref{lem:kazhdan}, applied to the restriction of the representation to each $H_k$, there is $C$ depending only on $\varepsilon$ and $r$ such that $D_v(H_k)\leq CD_v(\Sigma^{(k)})$ for every $k$. By the second condition and the triangle inequality again, $D_v(\Sigma^{(k)})\leq\ell D_v(T)$. All in all, we obtain
    $$
    D_{v}(G)\leq\ell\max_k D_{v}(H_{k})+\ell D_{v}(T)\leq C\ell\max_k D_{v}(\Sigma^{(k)})+\ell D_{v}(T)\leq(C\ell+1)\ell D_{v}(T)
    $$
    and we are done by the other direction of \cref{lem:kazhdan}.
\end{proof}

\section{Construction of the two generators}
\label{sec:pair}
The following general lemma will allow us to write Kassabov's expanding generators of \cref{thm:kassabov} as products of two commutators of involutions, from which we will define our involution $b$.

\begin{lemma}
    Every $\sigma\in A_m$ can be written as $\sigma=[u,v][u',v']$ where $u,v,u',v'\in S_m$ are involutions.
\end{lemma}
\begin{proof}
    First we claim that the squares in $S_m$ are exactly the commutators of involutions in $S_m$. Indeed, given two involutions $u,v\in S_m$, their commutator $[u,v]=uvuv=(uv)^2$ is a square. Conversely, we need to show that every permutation $x\in S_m$ is a product $uv$ of two involutions (we allow the identity as an involution), since then $x^2=[u,v]$. It suffices to show it for a single cycle from the permutation's decomposition into cycles with disjoint supports. So assume $(x_1\ x_2\ \dots\ x_d)\in S_m$ with indices taken modulo $d$. Consider the involutions $u(x_i)=x_{1-i}$ and $v(x_i)=x_{-i}$. So $uv(x_i)=x_{i+1}$ as desired.

    Now it remains to show that every even permutation $\sigma\in A_m$ can be written as a product of two squares. Every cycle $w$ of odd length $N$ in $\sigma$ is a square since $w=(w^{(N+1)/2})^2$. For a cycle $x$ of even length $d$, write
    $$
    (x_1\ x_2\ \dots\ x_d)=(x_1\ x_2\ \dots\ x_{d-1})(x_{d-1}\ x_d)
    $$
    The first factor is a cycle of odd length, thus a square. Together we get $\sigma=yz$, where $y$ is a product of disjoint cycles of odd length, and $z$ is a product of disjoint transpositions. So $y$ is a square, and since $\sigma$ and $y$ are even, the number of transpositions in $z$ is even. Group them into pairs, and since $\left(p\ q\right)\left(r\ s\right)=\left(p\ r\ q\ s\right)^{2}$, $z$ is a square as well.
\end{proof}

\paragraph{The pair of generators.} We now define the two generators for $A_n$ and $S_n$. Let $r$ be the constant from \cref{thm:kassabov}. Let $M=\left\{ 2^{j}\right\} ^{4r}_{j=0}$ and let $L=2^{4r}$ be its maximal element. Assume $n\geq 16L$; the finitely many smaller $n$'s can be treated easily, see \cref{rem:small-n}.
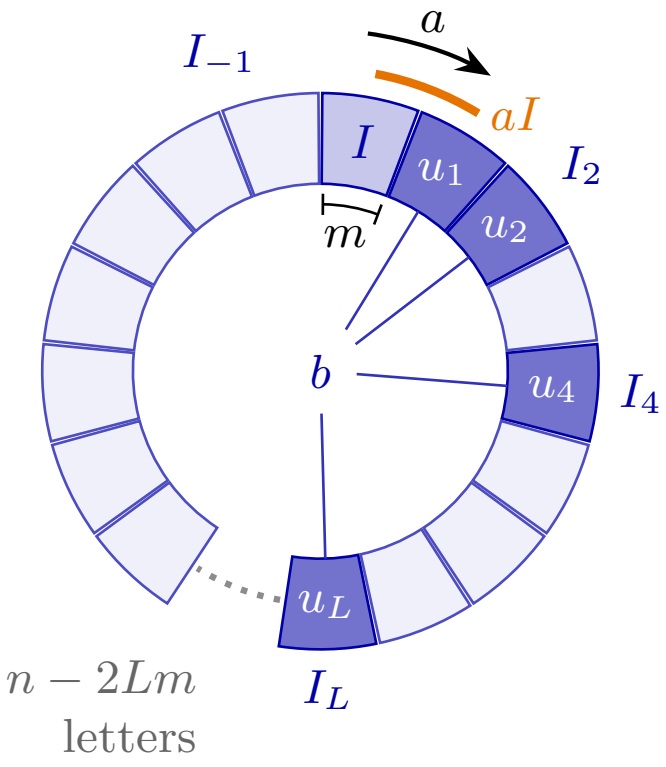
\begin{wrapfigure}{r}{5.4cm}
\centering
\begin{tikzpicture}[scale=.8,font=\footnotesize,>=Stealth]
  \foreach \k/\d/\f in {-7/figL!70/6,-6/figL!70/6,-5/figL!70/6,-4/figL!70/6,-3/figL!70/6,-2/figL!70/6,-1/figL!70/6,
                        0/figL/22,1/figL/55,2/figL/55,3/figL!70/6,4/figL/55,5/figL!70/6,6/figL!70/6,7/figL!70/6,8/figL/55}{
    \pgfmathsetmacro\s{89.6-21*\k}\pgfmathsetmacro\e{69.4-21*\k}
    \path[draw=\d,fill=figL!\f,line width=.5pt] (\s:1.55) arc[start angle=\s,end angle=\e,radius=1.55]
      -- (\e:2.3) arc[start angle=\e,end angle=\s,radius=2.3] -- cycle;}
  \draw[black!45,line width=1.2pt,dash pattern=on 1.2pt off 2pt] (-100:1.92) arc[start angle=-100,end angle=-122,radius=1.92];
  \node[black!60,anchor=north east,align=right,font=\footnotesize] at (-111:2.38) {$n-2Lm$\\letters};
  \node[figL] (b) at (0,0) {$b$};
  \foreach \k/\l in {1/1,2/2,4/4,8/L}{
    \pgfmathsetmacro\c{79.5-21*\k}
    \draw[figL!80,line width=.5pt,shorten <=1pt] (b) -- (\c:1.55);
    \node[white] at (\c:1.93) {$u_{\l}$};}
  \node[figL] at (79.5:1.93) {$I$};
  \foreach \k/\l/\an in {2/I_2/south west,4/I_4/west,8/I_L/north,-1/I_{-1}/south east}{
    \pgfmathsetmacro\c{79.5-21*\k}
    \node[figL,anchor=\an,inner sep=2pt] at (\c:2.38) {$\l$};}
  \draw[black,{Bar[width=4pt]}-{Bar[width=4pt]},line width=.5pt] (89.6:1.38) arc[start angle=89.6,end angle=69.4,radius=1.38];
  \node at (79.5:1.13) {$m$};
  \draw[figR,line width=1.6pt] (79.5:2.5) arc[start angle=79.5,end angle=58.5,radius=2.5];
  \node[figR,anchor=west,inner sep=2pt] at (58.5:2.5) {$aI$};
  \draw[->,thick] (82:2.82) arc[start angle=82,end angle=60,radius=2.82];
  \node[anchor=south,inner sep=2pt] at (71:2.86) {$a$};
\end{tikzpicture}
\caption{The permutations $a$ and $b$, for $M=\{1,2,4,8\}$.}
\label{fig:pair}
\end{wrapfigure}
Let $m\geq 8$ be the maximal multiple of $4$ such that $n\geq 2Lm$. Identify the set of letters which the group $G\in\{S_n,A_n\}$ permutes with $\mathbb{Z}/n\mathbb{Z}$, and define the permutation $a$ by
\begin{gather*}
a(x)=x+m/2\pmod{n},\\
I=\{0,\dots,m-1\}\subset\mathbb{Z}/n\mathbb{Z}, \qquad I_j=a^{2j}I=I+jm
\end{gather*}
Note that $a$ is even as it is an even power of the rotation $x\mapsto x+1$, and that the intervals $I_j$ for $-L<j\leq L$ are disjoint. Now, identify $\operatorname{Alt}(I)$ with $A_m$, and let $\Sigma_m$ be its generating set from \cref{thm:kassabov}, with at most $r$ generators. By the previous lemma, each of them can be written using 4 involutions on $I$, resulting in a finite list of at most $4r$ involutions which we denote by $u_j$ for $j\in M\setminus\{L\}$, padding with the identity if necessary. Finally, we define $b$ by
$$
b=\prod_{j\in M}a^{2j}u_{j}a^{-2j}
$$
where $u_L$ is a transposition or the identity, making $b$ odd if $G=S_n$ and even if $G=A_n$. In words, for any $j\in M$, $b$ acts on $I_j$ as $u_j$ acts on $I$, and it fixes all other letters. These intervals are disjoint, so $b^2=1$. Also $b\neq1$, since the $u_j$ are not all trivial, and $a^2\neq1$, so the graph is cubic. \Cref{fig:pair} illustrates this picture with $M=\{1,2,4,8\}$.

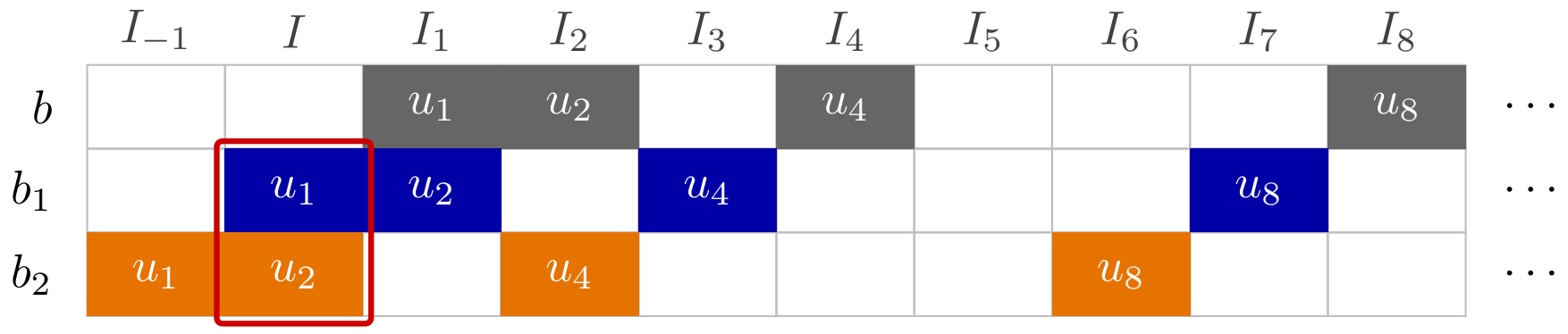
\begin{figure}[h!]
\centering
\begin{tikzpicture}[x=1.02cm,y=.62cm,font=\small]
  \foreach \i in {-1,...,8}{
    \node[black!75] at (\i,2.9) {\ifnum\i=0 $I$\else $I_{\i}$\fi};
    \foreach \y in {0,1,2}
       \draw[black!25] (\i-.5,\y-.5) rectangle ++(1,1);}
  \foreach \row/\lab/\off/\col in {2/b/0/black!60,1/b_1/1/figL,0/b_2/2/figR}{
    \node[left] at (-1.62,\row) {$\lab$};
    \foreach \i in {1,2,4,8}{
      \fill[\col] (\i-\off-.5,\row-.5) rectangle ++(1,1);
      \node[white] at (\i-\off,\row) {$u_{\i}$};}
    \node at (9,\row) {$\cdots$};}
  \draw[figF,very thick,rounded corners=1.2pt] (-.56,-.59) rectangle (.56,1.59);
\end{tikzpicture}
\caption{The permutations $b$, $b_1$ and $b_2$. The supports of $b_1$ and $b_2$ intersect only on $I$.}
\label{fig:supports}
\end{figure}

Now, for $i\in M$, define $b_i=a^{-2i}ba^{2i}$. That is, $b_i$ rotates $b$ anticlockwise so that $u_j$ now acts on $I_{j-i}$. Note that for $i\neq j\in M$ the supports of $b_i$ and $b_j$ intersect only on $I$. Indeed, $b_i$ is supported on the blocks $I_{i'-i}$ and $b_j$ on the blocks $I_{j'-j}$ where $i',j'\in M$. All these blocks are among the disjoint intervals above, since $-L<i'-i<L$. They intersect precisely if $i'-i=j'-j$, namely $i'-j'=i-j$. A nonzero difference of two powers of 2 determines both of them, so $i'=i,j'=j$ and the intersection is $I$. This is illustrated in \cref{fig:supports}. On $I$, $b_i$ acts as $u_i$ and $b_j$ as $u_j$, and outside $I$ they commute. All in all, we conclude:
\begin{corollary}
\label{cor:commutator}
    For every $i,j\in M$, $[b_i,b_j]=[u_i,u_j]$.
\end{corollary}

Let $H_k=a^k\operatorname{Alt}(I)a^{-k}=\operatorname{Alt}(a^kI)\cong A_m$ and $\Sigma^{(k)}=a^k\Sigma_ma^{-k}\subseteq H_k$ for $k\geq0$. We can now write the elements of $\Sigma^{(k)}$ as short words in our generators, as needed for the second condition of \cref{lem:principle}. Moreover, we show that these words have even length, which will help us prove \emph{two-sided} expansion in \cref{sec:proof}.
\begin{corollary}
\label{cor:short-words}
    Every element of $\Sigma^{(k)}$ is a word of even length at most $40L+2k$ in $a,a^{-1},b$.
\end{corollary}
\begin{proof}
    By construction, every $\sigma\in \Sigma_m$ is a product of two commutators of the form $[u_i,u_j]=[b_i,b_j]$. Each $b_i$ is a word of odd length $4i+1\leq4L+1$, and since $\sigma$ is a word of length $8$ in the $b_i$'s, it is of even length at most $32L+8\leq40L$, and conjugation by $a^k$ adds $2k$ letters.
\end{proof}

\section{Bounded generation by interval subgroups}
\label{sec:spread}
The goal of this section is to show that $A_n$ is a bounded-length product of the subgroups $H_k$, as needed for the first condition of \cref{lem:principle}.

\begin{lemma}
\label{lem:bounded-gen}
    Let $X,Y$ be finite sets such that $|X\cap Y|\ge2$ and $|Y\setminus X|\le |X\cap Y|$. Then $$\operatorname{Alt}(X\cup Y)=\operatorname{Alt}(X)\operatorname{Alt}(Y)\operatorname{Alt}(X)$$
\end{lemma}
\begin{proof}
    Denote $J=Y\setminus X$, so $X\cup Y=X\sqcup J$, and let $\tau$ be a transposition on $X\cap Y$ (which exists since $|X\cap Y| \ge 2$). The inclusion $\supseteq$ is clear. For the other inclusion, let $g\in\operatorname{Alt}(X\cup Y)$. It suffices to show that there exist $h\in \operatorname{Alt}(X)$ and $h'\in \operatorname{Alt}(Y)$ such that $h'hg\in\operatorname{Alt}(X\cup Y)$ fixes $J$, thus $h'hg\in\operatorname{Alt}(X)$ and $g=h^{-1}h'^{-1}(h'hg)\in\operatorname{Alt}(X)\operatorname{Alt}(Y)\operatorname{Alt}(X)$.

    Indeed, since $|g(J)\cap X|\le |J|\le |X\cap Y|$, there exists $h\in \operatorname{Sym}(X)$ such that $h(g(J)\cap X)\subseteq X\cap Y$. Since $h$ fixes $J$, we obtain:
    $$
    hg(J)=h(g(J)\cap X)\sqcup h(g(J)\cap J)\subseteq (X\cap Y)\sqcup J = Y
    $$
    In fact, $h$ can be chosen to be in $\operatorname{Alt}(X)$: otherwise, replace $h$ by $\tau h$, which does not affect this since $\tau$ preserves $X\cap Y$. Finally, we pick $h'\in \operatorname{Sym}(Y)$ such that $h'hg(x)=x$ for every $x\in J$, and as before, if it is not even, we replace it by $\tau h'$, which does not affect this as $\tau$ fixes $J$.
\end{proof}

Now, take the intervals $I,aI,a^2I,\dots$ until they cover $\mathbb{Z}/n\mathbb{Z}$. By the maximality of $m$ and since $m\ge 8$,
$$2Lm\leq n\leq 2L(m+4)\le 3Lm$$
so $n/m\leq 3L$, and thus the intervals cover $\mathbb{Z}/n\mathbb{Z}$ after a bounded number of steps. At each step we apply \cref{lem:bounded-gen} with $X$ the union of the intervals taken so far and $Y$ the next one. They share at least $m/2\geq4$ letters, and $Y$ has at most $m/2$ other letters, so the conditions hold. If $\operatorname{Alt}(X)$ is a product of $P$ of the subgroups, then $\operatorname{Alt}(X\cup Y)$ is a product of $2P+1$ of them. Since the number of steps is bounded, we conclude:

\begin{corollary}
\label{cor:bounded-length-An}
    There is a constant $K$ such that for every $n\geq16L$, $A_n$ is a product of at most $K$ of the subgroups $H_k$ with $0\leq k\leq K$.
\end{corollary}

\section{Proof of the spectral gap}
\label{sec:proof}
We are now in a position to prove \cref{thm:main}.
\begin{proof}
    We assume $n\geq 16L$; the finitely many smaller $n$'s are treated in \cref{rem:small-n}. Let $T=\{a,a^{-1},b\}$ for $a,b$ constructed in \cref{sec:pair}. In order to prove a \emph{two-sided} spectral gap, it will be convenient to consider $T^2$, the symmetric multiset of words of length 2 in $T$, counted with multiplicity. So $|T^2|=9$, and $A_{T^2}=A_T^2$. Thus, proving a one-sided spectral gap for $A_{T^2}$ will mean that every eigenvalue $\lambda$ of $A_T$ on $\mathbf{1}^\perp$ satisfies $\lambda^2\leq9-\delta$ for some absolute $\delta>0$, thus $|\lambda|\leq 3-\delta'$ for some absolute $\delta'>0$, as desired. In particular, $3$ is a simple eigenvalue, so $a,b$ generate $G$.

    We apply \cref{lem:principle} to $T^2$ and the subgroups $H_k$ for $0\leq k\leq K$. Conjugation by $a^k$ is an isomorphism from $\operatorname{Alt}(I)\cong A_m$ to $H_k$ which sends $\Sigma_m$ to $\Sigma^{(k)}$. Thus by \cref{thm:kassabov} all the graphs $\operatorname{Cay}(H_k,\Sigma^{(k)})$ are one-sided $\varepsilon$-expanders for the same $\varepsilon$, and $|\Sigma^{(k)}|\leq r$. We verify the two conditions of \cref{lem:principle}:
    \begin{enumerate}
        \item By \cref{cor:bounded-length-An}, every even $g\in G$ is a product of at most $K$ elements of the $H_k$'s. If $G=S_n$ and $g$ is odd, then $g=(ab)h$ where $ab\in T^2$ and $h=(ab)^{-1}g$ is even, since $a$ is even and $b$ is odd.

        \item By \cref{cor:short-words}, every element of the $\Sigma^{(k)}$'s is a word of even length at most $40L+2K$ in $T$, i.e. a word of length at most $20L+K$ in $T^2$.
    \end{enumerate}
    Since $\varepsilon,r,K,L$ do not depend on $n$, the expansion is uniform in $n$. That concludes the proof.
\end{proof}

\begin{remark}
    \label{rem:small-n}
    Since $L$ is a constant, there are only finitely many $n<16L$. For each of them we simply choose some generators $a,b$ of $G$ with $b$ an involution, where $a$ is even and $b$ is odd if $G=S_n$. The graph is then connected and not bipartite, so it has some two-sided spectral gap, and we take the minimum over these finitely many graphs. Such generators exist: for $A_n$, any involution $b\neq1$ belongs to a generating pair \cite[Corollary, p.~745]{GK00}, which can be found by a finite search. For $S_n$, take $a=(1\ 2\ \dots\ n)$ and $b=(1\ 2)$ if $n$ is odd, and $a=(1\ 2\ \dots\ n-1)$ and $b=(1\ n)$ if $n$ is even.
\end{remark}

\section*{Further questions}

Our pairs for $A_n$ are carefully constructed. Does a \emph{random} pair expand as well, with probability tending to one? This is open even for a larger fixed number of elements \cite{BGGT15,BL22}.

It would also be interesting to optimize the spectral gap. How good can it be? Is there a fixed degree $k$ for which infinitely many of the groups $A_n$ or $S_n$ have $k$-regular Ramanujan Cayley graphs? For $A_n$ this is asked in \cite[Problem~3.1(c)]{BL22}, and to our knowledge it is still open. Both a positive result and a non-existence result would be very interesting.

\section*{Acknowledgments}
I would like to thank Alex Lubotzky and Shai Evra for useful discussions and comments. I am particularly thankful to Elad Tzalik, who read early drafts of this manuscript and suggested many improvements that significantly clarified its exposition.

\section*{AI methodology}
The initial draft of the proof was produced by ChatGPT (Astra) and Claude (Opus). I worked with both models to simplify the argument and clarify its underlying ideas. I then rewrote the proof independently, trying to make the argument as short and transparent as possible. I also used these models in reviewing and editing the manuscript, including its mathematical arguments, computations and references.

\bibliographystyle{alpha}
\small
\bibliography{references}

\end{document}